\RequirePackage[T1]{fontenc}
\documentclass[journal]{IEEEtran}
\newcommand{\beq}{\begin{equation}}
\newcommand{\eeq}{\end{equation}}
\newcommand{\bsq}{\begin{subequations}}
\newcommand{\esq}{\end{subequations}}
\newcommand{\bq}{\begin{eqnarray}}
\newcommand{\eq}{\end{eqnarray}}
\newcommand{\bqn}{\begin{eqnarray*}}
\newcommand{\eqn}{\end{eqnarray*}}

\usepackage{amsmath,amsfonts}
\usepackage{amssymb}
\usepackage{amsthm}
\usepackage{array}
\usepackage{booktabs}
\usepackage{cite}
\usepackage{graphicx}
\usepackage{multirow}
\usepackage[caption=false,font=normalsize,labelfont=normalfont,textfont=normalfont]{subfig}
\usepackage{textcomp}
\usepackage{stfloats}
\usepackage{url}
\usepackage{verbatim}
\usepackage{xcolor}
\usepackage[ruled,vlined]{algorithm2e}

\newtheoremstyle{boldplain}
  {\topsep}
  {\topsep}
  {\normalfont}
  {}
  {\bfseries}
  {.}
  { }
  {}

\theoremstyle{boldplain}

\newtheorem{proposition}{Proposition}
\newtheorem{definition}{Definition}
\newtheorem{remark}{Remark}

\newcommand{\R}{\mathbb{R}}
\newcommand{\Jset}{\mathcal{J}}
\newcommand{\Cset}{\mathcal{C}}
\newcommand{\Tset}{\mathcal{T}}
\newcommand{\Xset}{\mathcal{X}}
\newcommand{\Yset}{\mathcal{Y}}
\newcommand{\Fbox}{\mathcal{F}}

\SetNlSty{textnormal}{}{:}
\SetAlgoNlRelativeSize{0}
\SetNlSkip{0.5em}
\SetKwInput{KwOut}{Output}
\SetKwInput{KwPar}{Parameters}
\SetKwFor{ForEach}{for each}{do}{end}
\SetCommentSty{textit}
\SetArgSty{textup}
\DontPrintSemicolon
\SetInd{0.5em}{1.0em}
\SetAlFnt{\footnotesize}
\newenvironment{algorithmH}{\begin{algorithm}[!t]}{\end{algorithm}}

\begin{document}
\bstctlcite{IEEEtranBSTCTL:no-dash}

%\title{Feasibility-Guaranteed Spatio-Temporal Power Flexibility for AI Data Centers via Bilevel Quantum Optimization}
\title{Quantum-Enabled Fast Characterization of Spatiotemporal Flexibility of AI Data Centers}

\author{Yingshuo Gu,
        Xi Weng,
        Yue Chen,~\IEEEmembership{Senior Member,~IEEE}
        \thanks{This work was supported by the  NSFC/RGC Joint Research Scheme (Grant No. 72561160161 and N\_CUHK422/25). }
%\thanks{This work was supported by the National Natural Science Foundation of China (NSFC) and the Hong Kong Research Grants Council (RGC)  under the NSFC/RGC Joint Research Scheme (Grant No. 72561160161 and N\_CUHK422/25).  \textit{(Corresponding author: Yue Chen)}}
\thanks{Y. Gu and Y. Chen are with the Department of Mechanical and Automation Engineering, The Chinese University of Hong Kong, Hong Kong, China (e-mail: \{ysgu, yuechen\}@mae.cuhk.edu.hk).}
\thanks{X. Weng is with the Guanghua School of Management, Peking University, China (email: wengxi125@gsm.pku.edu.cn)}}

\markboth{Draft Manuscript, 2026}%
{Gu \MakeLowercase{\textit{et al.}}: Spatiotemporal Power Flexibility of AI Data Centers}

%\IEEEaftertitletext{\vspace{-1\baselineskip}}
\maketitle

\begin{abstract}
The rapid growth of artificial intelligence (AI) has made data centers (DCs) a major electricity load. By deferring batch workloads and reallocating them across sites, DCs can provide spatiotemporal power flexibility to the grid. This paper studies the problem of characterizing AI DC power flexibility, which is timely yet challenging: there is no consensus on how such flexibility should be quantified, and the complex operational constraints of DCs make the problem computationally demanding. {We first develop an optimization model that quantifies the spatiotemporal power flexibility of DCs considering the coupling between spatial workload allocation and temporal workload scheduling.} The model yields a power flexibility region within which the grid operator can select an operating point, which guarantees the operational feasibility of the DCs without knowledge of the DCs' internal constraints. To solve the model efficiently, we propose a quantum-enabled solution method that decomposes the model into two levels: an upper-level workload allocation problem, solved using Pauli correlation encoding on a gate-based quantum computer, and a set of lower-level per-DC flexibility maximization problems, whose binding constraints are predicted by a quantum restricted Boltzmann machine implemented on a special-purpose quantum computer. Case studies show that the proposed method reduces computation time by more than 99.7\% on large systems compared to classical optimization solvers, with little sacrifice of accuracy. We further validate the method on real quantum hardware, namely the OriginQ Wukong superconducting processor and the QBoson-1000 coherent Ising machine, and obtain results close to those from emulation.
% The growth of artificial intelligence (AI) has made data centers (DCs) a
% major electricity load. By deferring batch workloads and allocating them
% among sites, DCs can offer spatiotemporal power flexibility to the grid.
% In this paper, we characterize the power flexibility region of each DC by
% lower and upper bounds of its grid power over the horizon, and prove that any
% power trajectory within the region is achievable. Since the jobs of a
% workload class share datasets, each class must be assigned to a single DC,
% and this assignment reshapes the region of every DC. Maximizing the total
% flexibility is thus a mixed-integer linear program (MILP) whose allocation
% space grows combinatorially with the system size. Consequently, the solution
% time of classical solvers rises sharply, making quantum computing a promising
% alternative. However, directly encoding the MILP requires far more qubits
% than current quantum hardware provides. We therefore propose a quantum-enabled
% method that decomposes the MILP into a workload
% allocation problem, searched by Pauli correlation encoding on a gate-based
% quantum computer, and per-DC flexibility maximization problems, whose active
% constraints are predicted by a quantum restricted Boltzmann machine on a
% coherent Ising machine. Case studies show that the method retains most of the
% optimal flexibility while reducing the computation time by over 99.7\% for
% large systems, and real quantum hardware yields results close to emulation.
\end{abstract}


\section{Introduction}
\label{sec:intro}

\IEEEPARstart{T}{he} rapid development of artificial intelligence (AI) has
made data centers (DCs) one of the fastest-growing electricity loads, and their
consumption is projected to more than double by 2030~\cite{iea2025energyai}.
Much of the computing demand of AI DCs comes from batch workloads, such as
model training and fine-tuning. These workloads can be deferred within their completion deadlines, which provides temporal power flexibility to the grid, and they can be allocated among geographically distributed sites, which provides spatial flexibility. As the energy consumption of DCs continues to grow and the share of variable renewable generation
rises, this spatiotemporal flexibility is becoming an increasingly valuable resource for maintaining the reliable operation of modern power systems.

Extensive research has investigated power system dispatch that exploits the spatiotemporal flexibility of DCs~\cite{wu2023incentivizing,tsiligkaridis2025distributed,li2024computation}. Most existing studies, however, assume that the system operator has complete information about the DCs, including detailed workload requests and on-site photovoltaic (PV) generation. In practice, such information is rarely available to the operator, because DC operators are reluctant to disclose commercially sensitive data owing to privacy concerns. It is therefore essential to quantify and represent DC flexibility in a grid-usable form, i.e., one that enables the operator to select DC operating points that are guaranteed to be feasible and that fully
exploit the available flexibility, without access to the internal details of the DCs. The need above motivates this work.

Although this problem is timely and important, it is also challenging for two reasons. First, unlike optimal dispatch, which has well-established formulations, there is no consensus on how the power flexibility of DCs should be modeled and characterized. An appropriate characterization should be compact and explicit enough for the system operators to embed directly into their dispatch model, while also guaranteeing that every operating point it contains is achievable by the DCs. Second, characterizing DC flexibility involves complicated operational constraints, including but not limited to those on workload allocation and energy management. The resulting model is
a high-dimensional optimization problem with both binary and continuous
variables, which is computationally demanding, if not intractable, to solve.

\looseness=-1 This paper proposes an optimization model to quantify the spatiotemporal flexibility of DCs and solves it using quantum computing, a promising paradigm for combinatorial optimization problems with many binary variables~\cite{morstyn2024opportunities}. Existing quantum computers fall into two categories: universal and special-purpose. Universal gate-based quantum computers are fully programmable and support qubit-efficient encodings that represent many binary variables with far fewer qubits~\cite{sciorilli2025towards}; however, their qubit counts and usable circuit depths remain limited by noise. Special-purpose quantum computers, such as coherent Ising machines (CIMs), are tailored to Ising problems~\cite{wang2013coherent}, but continuous variables and general constraints must first be reformulated
into an Ising form. Conventional approaches rely on one type of machine alone, mapping each binary variable to one qubit or spin and each continuous variable to several through binary expansion. The number of qubits required therefore grows rapidly with the problem size and quickly exceeds the capacity of current hardware. This paper instead combines the strengths of both types in a holistic framework that solves the DC flexibility characterization problem on state-of-the-art quantum hardware and achieves a practical speedup over optimization solvers on classical computers.

\subsection{Related Work}
\label{sec:intro_related}

\subsubsection{Power Flexibility Characterization}
The power flexibility of DCs has been studied in various forms. Some
works compute the exact feasible region of the power demands of multiple DCs
by multi-parametric programming~\cite{zhang2024power,chen2025energy}. Every
operating point in such a region is achievable, but computing the region
becomes intractable as the numbers of DCs and periods grow. Other works
characterize the flexibility in compact forms, such as the adjustable power
range of each DC, that can be embedded directly into
dispatch~\cite{han2026dispatchable,fan2026harnessing}. However,
these forms do not guarantee that every operating point within them is
achievable \cite{wang2026demand}. Existing characterizations thus face a trade-off between guaranteed
achievability and tractability, and how to characterize the flexibility of a
large number of DCs in a compact form with guaranteed achievability remains an
open question.

\subsubsection{Quantum Optimization Methods}
Existing quantum optimization methods for power system problems fall
into three classes, which differ mainly in how the binary and continuous variables
are handled. The first class encodes the whole problem as a quadratic
unconstrained binary optimization, with each continuous variable discretized
into several binary ones~\cite{lucas2014ising,ajagekar2019quantum}, which
requires many qubits even for small instances. The second class solves a
master problem of the binary variables on quantum devices and subproblems of
the continuous variables on classical solvers, coordinated iteratively by
Benders cuts or the alternating direction method of
multipliers~\cite{zhao2023optimal,nikmehr2022quantum}, but
the master problem still requires one qubit per binary variable. The third
class uses qubit-efficient encodings, such as quantum random access
optimization, which represent many binary
variables with few qubits~\cite{fuller2024qrao,nguyen2026scaling}, but leaves
the continuous variables to classical solvers. In all three classes, the qubit
requirement remains the bottleneck: handling the continuous variables on
quantum hardware requires a number of qubits that grows rapidly with the problem size, so
these variables are either discretized at a high qubit cost or left to
classical solvers.

\subsection{Contributions and Organization}
\label{sec:intro_contrib}

In this paper, we represent the spatiotemporal power flexibility of
multiple AI DCs in a grid-usable form and develop a quantum-enabled method to
solve the resulting optimization problem. Our main contributions are
two-fold:

1) \emph{Spatiotemporal Power Flexibility Characterization}: We characterize
the spatiotemporal power flexibility of AI DCs, which arises from both
allocating workloads among the DCs and deferring them within each DC over the
horizon. The flexibility of each DC is represented by a region bounded by two
power trajectories whose state changes satisfy ordering constraints, and we
prove that every power trajectory within the region is achievable. The grid
operator can thus embed the regions directly into their dispatch model and
dispatch each DC period by period without knowing its internal operation.

2) \emph{Quantum-Enabled Solution Method}: We develop a solution method
that combines a gate-based and a special-purpose quantum computer to handle both the
binary and continuous variables on quantum hardware. The gate-based
quantum computer searches the workload allocation with few qubits, and the
special-purpose quantum computer determines the operation of each DC without discretizing its continuous
variables. The method retains
most of the optimal flexibility while greatly reducing the computation time
compared with classical solvers on large systems, and is validated on real
quantum hardware.

The rest of this paper is organized as follows. Section~\ref{sec:model}
introduces the system model, and Section~\ref{sec:problem} formulates the
flexibility characterization problem. Section~\ref{sec:method} develops the
quantum-enabled solution method. Section~\ref{sec:case} presents the case
studies, and Section~\ref{sec:conclusion} concludes the paper.

\section{System Model}
\label{sec:model}

\begin{figure}[!t]
\centering
\includegraphics[width=\linewidth]{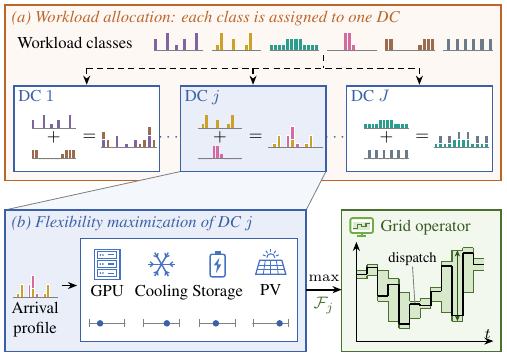}
\caption{Overview of the problem and system studied.% (a) Each workload class is assigned to one DC, and the arrival profile of each DC is the sum of those of its classes. (b) Given its arrival profile, each DC adjusts its GPU cluster, cooling system, storage, and PV to maximize its power flexibility region, within which the grid operator may dispatch any grid power trajectory.
}
\label{fig:system}
\end{figure}

We consider $J$ geographically distributed AI DCs indexed by
$j\in\Jset=\{1,\ldots,J\}$ that serve $C$ classes of batch computing
workloads indexed by $c\in\Cset=\{1,\ldots,C\}$ over a horizon of $T$
one-hour periods indexed by $t\in\Tset=\{0,\ldots,T-1\}$. Each DC is equipped with a GPU cluster, a cooling system, an energy storage system, and on-site PV generation, and purchases electricity from the power grid as needed. As shown in Fig.~\ref{fig:system}, all DCs are managed by a single DC operator, which allocates the batch workloads among them before the horizon begins. Each DC can schedule its GPU cluster, cooling system, energy storage, and PV generation to process its allocated workload. The DC operator reports the power flexibility of each DC to the grid operator as a power interval for each period, and the grid operator then sets the operating point of each DC within its interval.

\subsection{Workload Allocation}
\label{sec:model_alloc}

Each workload class collects the jobs of one application, such as a
training project. These jobs share datasets and model checkpoints, so
processing a class at several DCs would require replicating its data across
them~\cite{gu2014cost}. Each class is therefore assigned to a single DC.
Choosing the DC for each class provides spatial flexibility.
Let the binary variable $x_{c,j}=1$ if class $c$ is assigned to DC $j$, and
$x_{c,j}=0$ otherwise. The allocation satisfies
\begin{subequations}
\label{eq:alloc}
\begin{align}
    \sum_{j\in\Jset} x_{c,j} &= 1,~ \forall c \in \mathcal{C},
    \label{eq:alloc_unique}\\
    \sum_{c\in\Cset} x_{c,j} &= C/J,~\forall j \in \mathcal{J},
    \label{eq:alloc_balance}\\
    x_{c,j} &\in\{0,1\}, ~\forall c \in \mathcal{C},\ \forall j \in \mathcal{J}.
    \label{eq:alloc_binary}
\end{align}
\end{subequations}
Constraint~\eqref{eq:alloc_unique} assigns each class to exactly one DC, and
constraint~\eqref{eq:alloc_balance} assigns $C/J$ classes to each DC ($C$ is a
multiple of $J$) to distribute hosted datasets and applications evenly across
sites. We denote by $\Xset$ the set of balanced allocations
satisfying~\eqref{eq:alloc}.

Let $N_{c,t}$ be the number of class-$c$ jobs arriving in period $t$, and let
$g_c$ be the energy required to complete one class-$c$ job. The workload
arriving at DC $j$ in period $t$, measured by the energy required to process
it, is
\begin{equation}
\label{eq:demand}
    D_{j,t}(x)=\sum_{c\in\Cset} g_c N_{c,t}\, x_{c,j},
    ~ \forall j \in \mathcal{J},\ \forall t \in \mathcal{T}.
\end{equation}
Let $D_j(x)=(D_{j,0}(x),\ldots,D_{j,T-1}(x))$ denote the arrival profile of DC
$j$.

\subsection{Data Center Operation}
\label{sec:model_operation}

Given its arrival profile $D_j(x)$, each DC operates its GPU cluster, energy
storage, cooling, and PV generation to process the computing workload. Since each period lasts one hour, power
and energy over a period have the same numerical value, so the unit time step
is omitted below for simplicity.

\subsubsection{Workload Queue}
Batch AI workloads, such as model training, fine-tuning, and offline
inference, can tolerate delays of up to a few hours, provided that they
are completed by a deadline~\cite{radovanovic2023carbonaware}.
Arriving workloads wait in a queue until they are processed, which allows
each DC to shift its cluster-level computing power over time. Let
$p^B_{j,t}$ denote the power drawn by the GPU cluster of DC $j$ to process
batch workloads in period $t$, and let $q^B_{j,t}$ denote the backlog at
the beginning of period $t$, with a given initial backlog $q^B_{j,0}$.
The queue dynamics are governed by the following constraints:
\bsq
\label{eq:queue}
\begin{align}
     & q^B_{j,t+1}=q^B_{j,t}+D_{j,t}-p^B_{j,t}, && \forall t\in\mathcal{T},
    \label{eq:queue_dyn}\\
    & 0\le p^B_{j,t}\le \overline{P}^B_j, && \forall t\in\mathcal{T},
    \label{eq:queue_rate}\\
    & 0\le q^B_{j,t+1}\le K_j, && \forall t\in\mathcal{T},
    \label{eq:queue_backlog}\\
    & q^B_{j,t+1}\le \sum \nolimits_{k=t-d_j+2}^{t} D_{j,k}, && \forall t\in\mathcal{T}:\ t\ge d_j-1,
    \label{eq:queue_deadline}
\end{align}
\esq
where $\overline{P}^B_j$ is the processing power capacity of the GPU cluster,
$K_j$ is the backlog limit determined by the data storage capacity of the DC, and $d_j\in\{1,\ldots,T\}$ is the completion
deadline in periods. Constraint~\eqref{eq:queue_dyn} describes the evolution
of the backlog, and constraint~\eqref{eq:queue_backlog} keeps the backlog
nonnegative and within the limit at the end of every period. Under
first-in-first-out service, constraint~\eqref{eq:queue_deadline} ensures that
the initial backlog and all workloads arriving in periods $0,\ldots,t-d_j+1$
are completed by the end of period $t$: the initial backlog is cleared within
the first $d_j$ periods, every arrival in periods $0,\ldots,T-d_j$ is
completed within $d_j$ periods, and only arrivals from the last $d_j-1$
periods may remain for the next horizon.

%where $\overline{P}^B_j$ is the processing power capacity of the GPU cluster, $K_j$ is the backlog limit determined by the storage capacity of the DC, and $d_j\in\{1,\ldots,T\}$ is the completion deadline in periods. Constraint~\eqref{eq:queue_dyn} describes the evolution of the backlog, and constraint~\eqref{eq:queue_backlog} keeps the backlog nonnegative and within the limit at the end of every period. Under first-in-first-out service, constraint~\eqref{eq:queue_deadline} ensures that the initial backlog and all workload arriving in periods $0,\ldots,t-d_j+1$ are completed by the end of period $t$: the initial backlog is cleared within the first $d_j$ periods, every arrival in periods $0,\ldots,T-d_j$ is completed within $d_j$ periods, and only arrivals from the last $d_j-1$ periods may remain for the next horizon.

\subsubsection{Energy Storage}
Let $p^e_{j,t}$ be the storage power of DC $j$, positive when discharging and
negative when charging, and let $e^S_{j,t}$ be the stored energy at the
beginning of period $t$, with a given initial value $e^S_{j,0}$. The storage
constraints are
\bsq
\label{eq:storage}
\begin{align}
    & e^S_{j,t+1}=\eta_j e^S_{j,t}-p^e_{j,t}, ~ \forall t \in \mathcal{T},
    \label{eq:storage_dyn}\\
    & -\overline{P}^{ch}_j\le p^e_{j,t}\le \overline{P}^{dis}_j,
      ~ \forall t \in \mathcal{T},
    \label{eq:storage_power}\\
    & \underline{E}^S_j\le e^S_{j,t+1}\le \overline{E}^S_j,
      ~ \forall t \in \mathcal{T},
    \label{eq:storage_energy}
\end{align}
\esq
where $\eta_j\in(0,1]$ is the retention factor per period,
$\overline{P}^{ch}_j$ and $\overline{P}^{dis}_j$ are the charging and
discharging power limits, and $[\underline{E}^S_j,\overline{E}^S_j]$ is the
allowed range of stored energy. Constraint~\eqref{eq:storage_dyn} describes
the evolution of the stored energy, constraint~\eqref{eq:storage_power}
limits the charging and discharging power, and
constraint~\eqref{eq:storage_energy} keeps the stored energy within its
allowed range at the end of every period. %The stored energy at the end of the horizon, $e^S_{j,T}$, is carried over to the next scheduling horizon.

\subsubsection{Thermal Dynamics}
Let $p^C_{j,t}$ be the cooling power of DC $j$ in period $t$ and $\tau^H_{j,t}$ the
indoor temperature at the beginning of period $t$, with a given initial value
$\tau^H_{j,0}$. The servers convert
the power they draw into heat, which the cooling system removes to keep the
indoor temperature within an allowed range. This power consists of the
processing power $p^B_{j,t}$ and a constant idle power $P^{\mathrm{idle}}_j$
that powered-on servers draw regardless of the
workload.
Following~\cite{xie2024online}, the thermal constraints are
\begin{subequations}
\label{eq:thermal}
\begin{align}
  \!\!  & \!\!\!\!\tau^H_{j,t+1}\!=\!\tau^H_{j,t}+\kappa^B_j (P^{\mathrm{idle}}_j+p^B_{j,t})
      -\kappa^C_j p^C_{j,t}-\beta^C_{j,t},  \forall t \in \mathcal{T},
    \label{eq:thermal_dyn}\\
    & 0\le p^C_{j,t}\le \overline{P}^C_j, ~ \forall t \in \mathcal{T},
    \label{eq:thermal_power}\\
    & \underline{\tau}^H_j\le \tau^H_{j,t+1}\le \overline{\tau}^H_j,
      ~ \forall t \in \mathcal{T},
    \label{eq:thermal_temp}
\end{align}
\end{subequations}
where $\kappa^B_j>0$ is the temperature rise per unit of server power,
$\kappa^C_j>0$ is the temperature drop per unit of cooling power,
$\overline{P}^C_j$ is the maximum cooling power, and
$[\underline{\tau}^H_j,\overline{\tau}^H_j]$ is the allowed indoor
temperature range. The parameter $\beta^C_{j,t}$ represents the effect of
the ambient temperature.
Constraint~\eqref{eq:thermal_dyn} is a lumped energy balance of the server
room, constraint~\eqref{eq:thermal_power} limits
the cooling power, and constraint~\eqref{eq:thermal_temp} keeps the indoor
temperature within the allowed range. 

% where the GPU cluster raises the temperature and the cooling system lowers it
% with coefficients $\kappa^B_j>0$ and $\kappa^C_j>0$, respectively,
% $\overline{P}^C_j$ is the cooling capacity, and
% $[\underline{\tau}^H_j,\overline{\tau}^H_j]$ is the allowed indoor temperature
% band. The ambient temperature also affects the indoor temperature, and its
% effect is represented by $\beta^C_{j,t}$. The model is a lumped energy balance of the server
% room~\cite{parolini2012cps}, whose thermal mass lets the DC pre-cool or delay
% cooling within this band.

\subsubsection{Power Balance}
Let $p^G_{j,t}$ be the power purchased from the grid and
$p^{PV}_{j,t}$ the PV power used by DC $j$. The power balance and the
corresponding limits are
\begin{subequations}
\label{eq:balance}
\begin{align}
    & p^G_{j,t}+p^{PV}_{j,t}=P^{\mathrm{idle}}_j+p^B_{j,t}-p^e_{j,t}+p^C_{j,t},
      \quad \forall t,
    \label{eq:balance_eq}\\
    & 0\le p^{PV}_{j,t}\le \overline{P}^{PV}_{j,t},\quad p^G_{j,t}\ge 0,
      \quad \forall t,
    \label{eq:balance_limits}
\end{align}
\end{subequations}
where $\overline{P}^{PV}_{j,t}$ is the available PV power. PV power may be
curtailed, and the DC does not export power to the grid.

For each DC $j$, collect its operating variables as
$y_j=(p^B_j,p^e_j,p^C_j,p^{PV}_j,p^G_j)\in\R^{5T}$, where
$p^B_j=(p^B_{j,0},\ldots,p^B_{j,T-1})$ and similarly for the others. Given
$y_j$ and $D_j(x)$, the backlog, stored energy, and indoor temperature are
uniquely determined by~\eqref{eq:queue_dyn}, \eqref{eq:storage_dyn},
and~\eqref{eq:thermal_dyn}, so they are not listed as variables. Given an
arrival profile $D_j(x)$, the set of feasible operations of DC $j$ is the
polyhedron
\begin{equation}
\label{eq:feasible_set}
    \Yset_j(D_j(x))=\bigl\{y_j:\ \eqref{eq:queue},\ \eqref{eq:storage},\
    \eqref{eq:thermal},\ \eqref{eq:balance}\ \text{hold}\bigr\}.
\end{equation}
The DCs are coupled only through the allocation $x$, which determines every
$D_j(x)$ via~\eqref{eq:demand}.

\section{Spatiotemporal Power Flexibility of DCs}
\label{sec:problem}
Based on the system model in Section \ref{sec:model}, this section characterizes the
spatiotemporal power flexibility of the DCs. We first define the power
flexibility region of a DC, i.e., a set of per-period grid power
intervals within which the grid operator can dispatch the DC freely, and
derive a sufficient condition that guarantees its feasibility. We then
formulate an optimization problem that jointly determines the workload
allocation and the regions of all DCs to maximize the total weighted
flexibility.

% %The flexibility of a DC is the range of grid power trajectories that it can
% follow by adjusting its operation. Since the grid operator has no access to
% the internal operation of the DCs and dispatches them period by period, this
% flexibility is offered as an interval of grid power in each period that the
% DC can follow regardless of the dispatch in other periods. Such intervals are not unique: widening the
% interval in one period may narrow those in other periods, and how wide they
% can be depends on the workload allocated to each DC. Since wider intervals
% give the grid operator more room to adjust the power purchase of the DCs, we
% choose the workload allocation and the intervals to maximize the total
% flexibility, weighted by its value at each DC and in each period.

\subsection{Power Flexibility Region}
\label{sec:problem_box}

Given an allocation $x\in\Xset$, the feasible power set of DC $j$ is the
set of all grid power trajectories that it can follow, i.e.,
\begin{equation}
\label{eq:region}
    \mathcal{P}_j(x)=\bigl\{p^G_j:\ \exists\,(p^B_j,p^e_j,p^C_j,p^{PV}_j),\
    y_j\in\Yset_j\bigl(D_j(x)\bigr)\bigr\}.
\end{equation}
Unlike a conventional generator, whose flexibility is described by its
minimum and maximum power in each period, the flexibility of DC $j$ is hard
to describe period by period, since its backlog, stored energy, and indoor
temperature couple all periods. We therefore seek a time-decoupled flexibility region, i.e., a Cartesian
product of per-period intervals, that is contained in $\mathcal{P}_j(x)$.

\begin{definition}[Power Flexibility Region]
\label{def:box}
Given an allocation $x\in\Xset$, let $\check p^G_{j,t}$ and
$\hat p^G_{j,t}$, with $\check p^G_{j,t}\le\hat p^G_{j,t}$, be the lower
and upper bounds of the grid power interval of DC $j$ in period $t$. The
set
\[
    \Fbox_j=[\check p^G_{j,0},\hat p^G_{j,0}]\times\cdots\times
    [\check p^G_{j,T-1},\hat p^G_{j,T-1}]
\]
is a power flexibility region of DC $j$ if $\Fbox_j\subseteq\mathcal{P}_j(x)$,
i.e., if every grid power trajectory in $\Fbox_j$ is achievable.
\end{definition}

By Definition~\ref{def:box}, a power flexibility region is an inner
approximation of $\mathcal{P}_j(x)$. To construct such a region, we
consider two feasible operations of DC $j$, namely the upper trajectory
$\hat y_j=(\hat p^B_j,\hat p^e_j,\hat p^C_j,\hat p^{PV}_j,\hat p^G_j)$ and
the lower trajectory
$\check y_j=(\check p^B_j,\check p^e_j,\check p^C_j,\check p^{PV}_j,\check p^G_j)$,
whose grid powers $\hat p^G_j$ and $\check p^G_j$ serve as the upper and
lower bounds of the region. The feasibility of $\hat y_j$ and $\check y_j$
alone does not ensure that $\Fbox_j\subseteq\mathcal{P}_j(x)$. A
trajectory in $\Fbox_j$ may follow the upper bound in some periods and the
lower bound in others, and because the backlog, stored energy, and indoor
temperature accumulate over time, such switching may violate the state
limits. We therefore require the two trajectories to be ordered in the
grid power and in the per-period quantities that drive each state:
% By Definition~\ref{def:box}, a power flexibility region is an inner approximation of
% $\mathcal{P}_j(x)$. To construct such a region, we state a sufficient
% condition on two feasible operations of DC $j$, called the
% upper trajectory
% $\hat y_j=(\hat p^B_j,\hat p^e_j,\hat p^C_j,\hat p^{PV}_j,\hat p^G_j)$ and the
% lower trajectory
% $\check y_j=(\check p^B_j,\check p^e_j,\check p^C_j,\check p^{PV}_j,\check p^G_j)$,
% whose grid powers are the bounds $\hat p^G_j$ and $\check p^G_j$ of the region.
% Because the backlog, stored energy, and indoor temperature couple the periods,
% the feasibility of $\hat y_j$ and $\check y_j$ alone does not ensure
% $\Fbox_j\subseteq\mathcal{P}_j(x)$, as switching between the two bounds across
% periods may violate the state limits. We therefore order the grid power and the
% per-period terms that drive every cumulative state:
\begin{subequations}
\label{eq:order}
\begin{align}
    & \check p^G_{j,t}\le \hat p^G_{j,t}, && \forall t \in \mathcal{T},
    \label{eq:order_grid}\\
    & \check p^B_{j,t}\le \hat p^B_{j,t}, && \forall t \in \mathcal{T},
    \label{eq:order_batch}\\
    & \hat p^e_{j,t}\le \check p^e_{j,t}, && \forall t \in \mathcal{T},
    \label{eq:order_storage}\\
    & \kappa^B_j\check p^B_{j,t}-\kappa^C_j\check p^C_{j,t}
      \le \kappa^B_j\hat p^B_{j,t}-\kappa^C_j\hat p^C_{j,t},
      && \forall t \in \mathcal{T}.
    \label{eq:order_heat}
\end{align}
\end{subequations}
That is, in every period, the upper trajectory draws at least as much grid
power~\eqref{eq:order_grid}, processes at least as much
workload~\eqref{eq:order_batch}, discharges no more power from the
storage~\eqref{eq:order_storage}, and produces at least as much net
heat~\eqref{eq:order_heat} as the lower trajectory.
% In every period, the upper trajectory draws at least as much grid power
% \eqref{eq:order_grid}, processes at least as much workload
% \eqref{eq:order_batch}, discharges no more storage energy
% \eqref{eq:order_storage}, and produces at least as much net heat
% \eqref{eq:order_heat} as the lower trajectory.

\begin{proposition}
\label{prop:box}
Given an allocation $x\in\Xset$, suppose that
$\hat y_j,\check y_j\in\Yset_j\bigl(D_j(x)\bigr)$ satisfy~\eqref{eq:order}.
Then the set $\Fbox_j$ with lower bound $\check p^G_j$ and upper bound
$\hat p^G_j$ is a power flexibility region of DC $j$.
\end{proposition}

The proof of Proposition \ref{prop:box} is given in Appendix~\ref{app:box}. For any grid power trajectory
in $\Fbox_j$, it constructs a feasible operation as a period-by-period
convex combination of the two trajectories, with the weight in each period
chosen to match the dispatched grid power. The ordering
conditions~\eqref{eq:order} then ensure that the backlog, stored energy,
and indoor temperature of this operation lie between those of the two
trajectories and hence within their limits.
%It mixes the two trajectories period by period with the weight that reproduces the dispatched grid power, and uses the orderings~\eqref{eq:order} to keep the backlog, stored energy, and indoor temperature of the mixture between those of the two trajectories.

The construction used in the proof also yields the actual dispatch strategy
of each DC. Before
the horizon starts, the DC operator submits the power flexibility region
$\Fbox_j$ of each DC to the grid operator. In each period $t$, the grid
operator issues an operating set point
$p^G_{j,t}\in[\check p^G_{j,t},\hat p^G_{j,t}]$ to DC $j$, which computes the weight
\begin{equation}
\label{eq:exec_alpha}
    \alpha_{j,t}=
    \begin{cases}
      \dfrac{\hat p^G_{j,t}-p^G_{j,t}}{\hat p^G_{j,t}-\check p^G_{j,t}},
      & \hat p^G_{j,t}>\check p^G_{j,t},\\[2ex]
      1, & \hat p^G_{j,t}=\check p^G_{j,t},
    \end{cases}
\end{equation}
and sets the processing power to
\begin{equation}
\label{eq:exec_setpoint}
    p^{B}_{j,t}=\alpha_{j,t}\check p^{B}_{j,t}+(1-\alpha_{j,t})\hat p^{B}_{j,t},
\end{equation}
and likewise for $p^e_{j,t}$, $p^C_{j,t}$, and $p^{PV}_{j,t}$. The operation of the DC in
period $t$ depends only on the dispatch in period $t$, so the grid operator may
choose each period's dispatch after observing the previous ones, and
Proposition~\ref{prop:box} still guarantees feasibility. The grid operator
receives only the $2T$ bounds of each region and can embed them in its
dispatch model as limits on the grid power, so the DC operator need not
disclose its workload or device information.

\subsection{Flexibility Maximization}
\label{sec:problem_max}

By Proposition~\ref{prop:box}, any two feasible trajectories
satisfying~\eqref{eq:order} yield a power flexibility region, and the allocation
determines which trajectories are feasible through the arrival profiles. The DC operator therefore jointly chooses the
allocation and the trajectories of all DCs to maximize the total weighted
width of the power flexibility regions:
\begin{subequations}
\label{eq:P1}
\begin{align}
    \max_{x,\,\hat y,\,\check y}\quad
    & \sum_{j\in\Jset}\sum_{t\in\Tset}
      \lambda_{j,t}\bigl(\hat p^G_{j,t}-\check p^G_{j,t}\bigr)
    \label{eq:P1_obj}\\
    \text{s.t.}\quad
    & x\in\Xset,
    \label{eq:P1_alloc}\\
    & \hat y_j\in\Yset_j\bigl(D_j(x)\bigr),\
      \check y_j\in\Yset_j\bigl(D_j(x)\bigr), && \forall j\in\Jset,
    \label{eq:P1_feas}\\
    & \eqref{eq:order}, && \forall j\in\Jset,
    \label{eq:P1_order}
\end{align}
\end{subequations}
where $\hat y=(\hat y_1,\ldots,\hat y_J)$, $\check y=(\check y_1,\ldots,\check y_J)$, and $\lambda_{j,t}>0$ is the
weight assigned to the flexibility of DC $j$ in period $t$, which can be
set, e.g., according to the time-of-use price.
Problem~\eqref{eq:P1} is a mixed-integer linear program (MILP) with $CJ$
binary and $10JT$ continuous variables. It captures both
dimensions of flexibility: temporal flexibility is captured by the
trajectories of each DC, and spatial flexibility by the allocation $x$,
which determines the workload profile and hence the power flexibility
region of every DC.

\begin{remark}
\label{rem:adjust}
{The proposed method can be extended to adjust the allocation every $L$
periods, with a separate allocation satisfying~\eqref{eq:alloc} for each block
of $L$ periods. Since the allocation affects each DC only through $D_j$,
Proposition~\ref{prop:box} still holds and the method in
Section~\ref{sec:method} can be applied similarly.}
\end{remark}

\section{Quantum-Enabled Solution Method}
\label{sec:method}
Problem~\eqref{eq:P1} is a large-scale MILP that is computationally
demanding to solve. As shown in Section \ref{sec:case}, a classical optimization solver
may fail to solve it to optimum within the scheduling horizon on large
systems. This section therefore proposes a quantum-enabled solution method based on the problem structure and combines the strengths of universal gate-based and special-purpose quantum computers. 

The DCs are coupled only through the allocation $x$. Once $x$ is fixed,
problem~\eqref{eq:P1} separates into $J$ independent flexibility
maximization problems, one for each DC. We exploit this property to
decompose~\eqref{eq:P1} into two levels. Given the workload profile $D_j(x)$,
the lower level maximizes the flexibility of DC $j$:
\begin{equation}
\label{eq:lower}
\begin{aligned}
    W_j(D_j(x))=\max_{\hat y_j,\check y_j}\quad
    & \sum_{t\in\Tset}\lambda_{j,t}\bigl(\hat p^G_{j,t}-\check p^G_{j,t}\bigr)\\
    \text{s.t.}\quad
    & \hat y_j,\check y_j\in\Yset_j(D_j(x)),\ \eqref{eq:order}.
\end{aligned}
\end{equation}
The upper level then chooses the allocation $x$ that maximizes the total
flexibility of all DCs:
\begin{equation}
\label{eq:upper}
    \max_{x\in\Xset}\ \sum_{j\in\Jset} W_j\bigl(D_j(x)\bigr).
\end{equation}

\begin{figure}[!t]
\centering
\includegraphics[width=\linewidth]{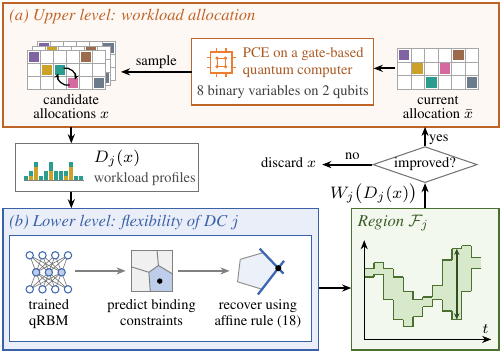}
\caption{Overview of the quantum-enabled solution method.}
\label{fig:method}
\end{figure}

After this decomposition, the binary variables appear only
in~\eqref{eq:upper} and the continuous variables only in~\eqref{eq:lower},
whose size does not grow with the number of DCs. We
solve~\eqref{eq:upper} on a universal gate-based quantum computer, whose
qubit-efficient encodings suit the many binary variables,
and~\eqref{eq:lower} with the aid of a special-purpose quantum computer.
The method iterates between the two levels, as shown in
Fig.~\ref{fig:method}. {The upper level proposes candidate allocations $x$,
and the lower level returns the flexibility $W_j(D_j(x))$ of each DC, which
decides whether a candidate replaces the current allocation $\bar x$.}

\subsection{Upper-level Problem via Pauli Correlation Encoding}
\label{sec:method_upper}
\begin{figure}[!t]
\centering
\includegraphics[width=\linewidth]{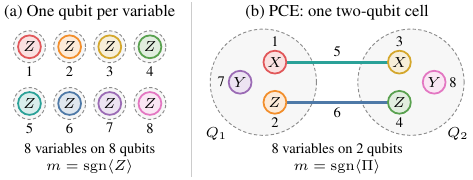}
\caption{Comparison of conventional encoding and qubit-efficient PCE.}
\label{fig:pce}
\end{figure}

We first solve problem~\eqref{eq:upper} on a gate-based quantum computer using qubit-efficient encoding based on Pauli
correlation encoding (PCE). The proposed PCE-based method is
a neighborhood search that improves the allocation $x$ by moving classes between DCs. The
binary variables encoded by PCE are the move
flags $M=[m_{c,j}]\in\{-1,1\}^{C\times J}$, one for each $x_{c,j}$, where
$m_{c,j}=1$ indicates that moving class~$c$ to DC~$j$ is worth trying and
$m_{c,j}=-1$ indicates otherwise. These flags determine how $x$ is updated. In each
round, the quantum computer samples the encoded flags to propose a batch of exchanges, each of
which swaps two classes located in different DCs and thus keeps the allocation balanced, as
required by~\eqref{eq:alloc_balance}. The exchanges that improve the objective are applied to the
current allocation $\bar x\in\Xset$. The search starts from the best of $N_{\mathrm{cand}}$ random balanced
allocations. Each round consists of four steps:

\emph{1) Encoding.} To store the move flags $m_{c,j}$ with few qubits, PCE represents them
by the observables of two-qubit cells~\cite{sciorilli2025towards}. Conventional encoding would use one qubit for each flag,
as shown in Fig.~\ref{fig:pce}(a), whereas one cell carries eight flags, as shown in
Fig.~\ref{fig:pce}(b), since the entanglement between the two qubits allows flags to be stored in
their joint observables as well as in those of each qubit. These observables are Pauli strings,
each of which measures one or both qubits in the $X$, $Y$, or $Z$ basis. A cell uses the three
single-qubit strings of each qubit, such as $X_1$, and the two-qubit strings $X_1X_2$ and
$Z_1Z_2$, where the subscripts indicate the qubits.

The $CJ$ flags are divided into $U=\lceil CJ/8\rceil$ groups $M_1,\ldots,M_U$, one for each
cell. Each flag $m_{c,j}\in M_u$ is stored in the sign of the expectation value of one Pauli
string $\Pi_{c,j}$ of cell~$u$, i.e., the expected product of its $\pm1$ measurement outcomes.
The state of cell~$u$ is chosen such that these signs agree with the flags as far as possible:
%We map problem~\eqref{eq:upper} onto PCE through a $C\times J$ matrix of move flags $M=[m_{c,j}]\in\{-1,1\}^{C\times J}$, which guides a neighborhood search
% over allocations. The search improves an incumbent allocation $\bar x\in\Xset$
% iteratively: in each round, it proposes a batch of exchanges, in which two
% classes in different DCs move to each other's DC, evaluates them
% by~\eqref{eq:lower}, keeps the improving ones, and updates the flags. Each
% exchange thus consists of two moves, and the flag $m_{c,j}=1$ marks the move of
% class~$c$ to DC~$j$ as worth trying, whereas $m_{c,j}=-1$ otherwise. {\color{red}A useful
% batch should favor the flagged moves while its proposals differ from one
% another.} We obtain such a batch by sampling: $M$ is encoded in a quantum state,
% and each measurement of the state yields a sampled flag matrix $\tilde M$, a
% random copy of $M$. Each sampled matrix proposes one exchange, so repeated
% measurements give a batch of different proposals.
\begin{equation}
\label{eq:cellstate}
    |\psi_u\rangle=\arg\max_{\||\psi\rangle\|=1}
    \sum_{m_{c,j}\in M_u}s_{c,j}m_{c,j}\langle\psi|\Pi_{c,j}|\psi\rangle,
\end{equation}
\looseness=-1 where $s_{c,j}\in\{-1,1\}$ is a fixed sign convention of the string $\Pi_{c,j}$ that is undone
at readout. It ensures that a cell whose flags are all $-1$, a common case, is read out
correctly. The solution is a unit eigenvector associated with the largest eigenvalue of the
$4\times4$ matrix $\sum_{m_{c,j}\in M_u}s_{c,j}m_{c,j}\Pi_{c,j}$, which is computed on a classical
computer.
%where each term is positive when the expectation value has the sign of its target. Because the sum equals $\langle\psi|H_u|\psi\rangle$ for the $4\times4$ matrix $H_u=\sum_{m_{c,j}\in M_u}\theta_{c,j}\Pi_{c,j}$, the maximizer is the leading eigenvector of $H_u$~\cite{hornjohnson}, computed classically.

\begin{figure}[!t]
\centering
\includegraphics[width=\linewidth]{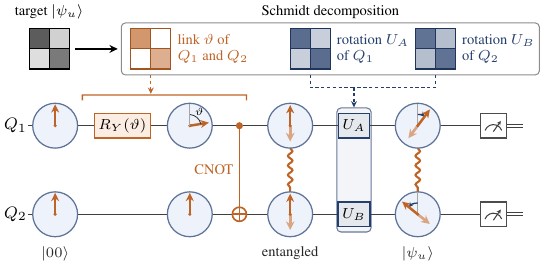}
\caption{Quantum circuit of PCE for state preparation and measurement.}
\label{fig:circuit}
\end{figure}

\emph{2) State preparation.} The quantum computer then prepares each state
$|\psi_u\rangle$ by a short circuit. Any two-qubit state admits a Schmidt
decomposition~\cite{nielsen2000quantum}, which gives
% The state is then prepared by a circuit obtained from its Schmidt
% decomposition~\cite{nielsen2000quantum},
\begin{equation}
\label{eq:schmidt}
\begin{aligned}
    |\psi_u\rangle&=(U_A\otimes U_B)\bigl(\cos\tfrac{\vartheta}{2}|00\rangle
    +\sin\tfrac{\vartheta}{2}|11\rangle\bigr)\\
    &=(U_A\otimes U_B)\,\mathrm{CNOT}\,
    \bigl(R_Y(\vartheta)\otimes I\bigr)|00\rangle,
\end{aligned}
\end{equation}
where the angle $\vartheta$ and the single-qubit gates $U_A$ and $U_B$ follow
from a singular value decomposition of
$|\psi_u\rangle$. Read from
right to left, the second line of~\eqref{eq:schmidt} is the circuit in
Fig.~\ref{fig:circuit}: $R_Y(\vartheta)$ on qubit~1 and a controlled-NOT (CNOT) gate from control qubit~1
to target qubit~2 entangle the two qubits to a degree set by $\vartheta$, and $U_A$ and $U_B$
then rotate the two qubits individually. Because the cells
share no qubits, they are prepared in parallel, or in batches matching device
capacity, by circuits of constant depth without variational training.

\emph{3) Sampling.} The prepared states are then measured. PCE makes the quantum computer a
natural sampler of the move flags. Measuring the cells returns random outcomes that tend to agree
with the encoded flags, so repeated measurements propose diverse exchanges that concentrate on the
flagged moves. The qubits of each of the
eight strings share one basis, so all strings are read under only three global
measurement settings, $X$, $Y$, or $Z$ on every qubit, regardless of the numbers of classes and DCs. One sample consists of
$N_{\mathrm{shot}}$ shots under each setting and gives a sampled flag matrix
$\tilde M$, whose entries are the signs of the measured expectation values with
the sign conventions removed. The circuits are determined once per round and
executed repeatedly to draw all $N_{\mathrm{cand}}$ samples.

\emph{4) Update.} Each sampled matrix $\tilde M$ proposes one exchange $(p,q)$ of classes $p$
and $q$, namely the one with the most positive flags on its two moves, with ties broken at random. The two DCs involved are then evaluated by~\eqref{eq:lower} to give its width
change $\Delta_{p,q}$. Exchanges that increase the total width,
$\Delta_{p,q}>0$, are accepted greedily in decreasing order of $\Delta_{p,q}$
while they involve disjoint DCs, and the moves of every evaluated exchange are
flagged according to whether its $\Delta_{p,q}$ is positive.

In summary, the proposed PCE-based method encodes the move flags in a few qubits and samples
them to improve the allocation iteratively. Conventional quantum optimization methods typically
assign one qubit to each binary variable, enforce the constraints by penalty terms, and train a
parameterized circuit. In contrast, the proposed method reduces the number of qubits from $CJ$ to
about $CJ/4$, which allows larger problems to be solved on the same hardware. It also keeps the
allocation feasible through exchanges, so no penalty terms are needed. Moreover, each cell is
prepared by a circuit with only one two-qubit gate and without variational training, which limits
the effect of hardware noise.

\subsection{Lower-level Problem via qRBM}
\label{sec:method_lower}

\begin{figure}[!t]
\centering
\includegraphics{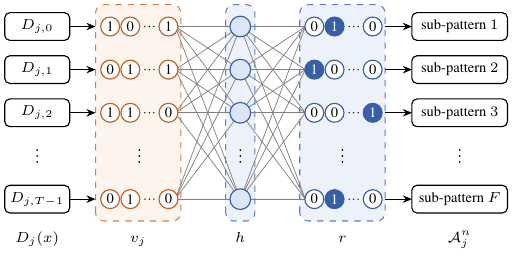}
\caption{Neural network architecture of the qRBM.}
\label{fig:qrbm}
\end{figure}

Each exchange proposed in Section~\ref{sec:method_upper} is evaluated by
solving the flexibility maximization problem~\eqref{eq:lower} for the two
DCs it involves. Under a fixed allocation $x$ and the corresponding
$D_j(x)$, the lower-level problem is a linear program (LP) with a compact
form:
\begin{equation}
\label{eq:plp}
    W_j(D_j(x))=\max_{z_j}\ \bigl\{w_j^{\top}z_j:\
    A_j z_j\le b_j+R_jD_j(x)\bigr\},
\end{equation}
where $z_j=(\hat y_j,\check y_j)\in\R^{10T}$ collects the two trajectories,
$w_j$ is the objective vector, and $A_j$, $b_j$, and $R_j$ are the
constraint matrix, the constant right-hand side, and the matrix through
which the workload profile enters the constraints, respectively.

We solve the LP~\eqref{eq:plp} using a quantum restricted Boltzmann
machine (qRBM) implemented on a special-purpose quantum computer.
Conventional approaches encode each continuous variable with several
binary variables, which is qubit-inefficient. Instead, we propose a novel approach based on multi-parametric
programming~\cite{pistikopoulos2020mpp}, which treats the workload profile
$D_j(x)$ as a parameter. According to this theory, the set of workload
profiles for which~\eqref{eq:plp} is feasible can be partitioned into
$N_j$ critical regions $\mathcal{D}_j^1,\ldots,\mathcal{D}_j^{N_j}$, such
that the constraints that are binding at the optimum are the same for all
$D_j(x)$ in a region. Let $\mathcal{A}_j^n$ denote the index set of the
binding constraints in critical region $\mathcal{D}_j^n$, and let $A_j^n$,
$b_j^n$, and $R_j^n$ denote the rows of $A_j$, $b_j$, and $R_j$ indexed by
$\mathcal{A}_j^n$. Except in degenerate cases, which can be handled using the
techniques in~\cite{chen2022robust}, $A_j^n$ is square and invertible, and
the optimal solution is
\begin{equation}
\label{eq:affine}
    z_j^*=(A_j^n)^{-1}\bigl(b_j^n+R_j^nD_j(x)\bigr),
    \quad \text{if}\ D_j(x)\in\mathcal{D}_j^n.
\end{equation}
Solving~\eqref{eq:plp} therefore reduces to predicting the critical region
that $D_j(x)$ belongs to, or equivalently its binding constraints, which
is a discrete decision that suits the qRBM.

We build one qRBM for each DC to predict the critical region from the
workload profile. The qRBM has three layers of binary units
(Fig.~\ref{fig:qrbm}). The visible layer $v_j$ encodes the workload
profile $D_j(x)$. The label layer $r$ indicates the predicted critical
region in one-hot form, i.e., one unit per critical region, of which
exactly one equals one. The hidden layer $h$ connects the two. The weights
and biases of the qRBM assign an energy $E_j(v_j,r,h)$ to every
configuration of the units, and a lower energy indicates a more likely
critical region.

\looseness=-1 However, the binding constraints can combine in many ways over the
horizon, which gives thousands of critical regions per DC and thus too
many label units. To reduce this number, we split the horizon into $F$
windows and assign each constraint to the window that contains the latest
period it involves. The binding constraints in one window form a
sub-pattern, so the binding constraints $\mathcal{A}_j^n$ of a critical
region are described by $F$ sub-patterns. The label layer is accordingly
divided into $F$ blocks, $r=(r_1,\ldots,r_F)$, where block $r_f$ selects
the sub-pattern of window $f$ in one-hot form. The number of label units
thus decreases from the number of critical regions $N_j$ to the total
number of sub-patterns. All blocks share the hidden layer, so the model
can still capture the dependence between windows caused by the backlog,
stored energy, and indoor temperature.

The qRBM is first trained offline. We sample $N_{\mathrm{train}}$ balanced
allocations uniformly at random, solve~\eqref{eq:plp} for each with a
classical solver, and record the workload profile and its binding
constraints. In each window, the most frequent sub-patterns that cover 99.8\% of the samples are kept
as classes, and each rare sub-pattern is replaced by the closest one that
is kept. The weights and biases are then trained to maximize the
likelihood of the recorded sub-patterns, both jointly over all windows and
for each window.

The trained qRBM is applied online to evaluate each exchange. We fix
$v_j$ by $D_j(x)$, so that the energy $E_j$ becomes a quadratic function
of the binary units $r$ and $h$, i.e., an Ising energy, whose low-energy
configurations are found by the
special-purpose quantum computer. The number of spins is reduced by keeping only the four most likely sub-patterns of each
window and removing the hidden units with known states.
The $N_{\mathrm{top}}$
label configurations $r$ of lowest energy are taken as candidates. Each
candidate gives a predicted critical region $\mathcal{D}_j^n$ with binding
constraints $\mathcal{A}_j^n$, from which~\eqref{eq:affine} recovers the
trajectories $z_j$ by solving a linear system. Since a prediction may be
wrong, each candidate is verified by two conditions:
\begin{subequations}
\label{eq:cert}
\begin{align}
    & A_jz_j\le b_j+R_jD_j(x), \label{eq:cert_primal}\\
    & (A_j^n)^{\top}\nu=w_j\ \text{for some}\
      \nu\ge0. \label{eq:cert_dual}
\end{align}
\end{subequations}
Condition~\eqref{eq:cert_primal} ensures that $z_j$ is feasible, so by
Proposition~\ref{prop:box} it defines a valid power flexibility region.
Condition~\eqref{eq:cert_dual} ensures that $z_j$ is also optimal
for~\eqref{eq:plp}, i.e., $z_j=z_j^*$. We return the lowest-energy
candidate that satisfies both conditions. If there is none, we return the
widest candidate that satisfies~\eqref{eq:cert_primal}, which is feasible
but may be suboptimal.

Algorithm~\ref{alg:method} summarizes the proposed method. Two properties
of its output hold: First, the allocation is balanced, since the search starts
from a balanced allocation and each exchange preserves the number of
classes at every DC. Second, every flexibility region returned to the
grid operator is defined by trajectories that
satisfy~\eqref{eq:cert_primal}, so by Proposition~\ref{prop:box} every
grid power trajectory in the region is achievable.

\begin{algorithmH}
\LinesNumbered
\caption{Quantum-Enabled Solution Method}
\label{alg:method}
\KwIn{problem data and trained qRBMs}
\KwPar{$N_{\mathrm{cand}}$, $N_{\mathrm{round}}$, $N_{\mathrm{stall}}$}
\KwOut{allocation $\bar x$ and flexibility regions $\{\Fbox_j\}_{j\in\Jset}$}
Initialize $\bar x$ as the best of $N_{\mathrm{cand}}$ random balanced allocations, and set all flags in $M$ to $-1$\;
\For{$k=1,\ldots,N_{\mathrm{round}}$}{
  \tcp{PCE on the gate-based quantum computer}
  Prepare $|\psi_u\rangle$ by~\eqref{eq:cellstate}--\eqref{eq:schmidt}\;
  Sample $\tilde M^{(1)},\ldots,\tilde M^{(N_{\mathrm{cand}})}$, each proposing
  an exchange $(p_n,q_n)$\;
  \tcp{qRBM on the special-purpose quantum computer}
  \ForEach{\textup{DC} $j$ \textup{of the proposed exchanges}}{
    Search low-energy label tuples $r$ of $E_j(v_j,r,h)$\;
    Recover $z_j$ by~\eqref{eq:affine} and certify it by~\eqref{eq:cert}\;
  }
  \tcp{Allocation update}
  Accept improving exchanges on disjoint DCs in decreasing order of
  $\Delta_{p_n,q_n}$\;
  Update $M$ by the signs of $\Delta_{p_n,q_n}$\;
  \lIf{$\bar x$ \textup{unchanged for} $N_{\mathrm{stall}}$ \textup{rounds}}{\textbf{break}}
}
\Return{$\bar x$ and $\{\Fbox_j\}_{j\in\Jset}$}\;
\end{algorithmH}

\section{Case Study}
\label{sec:case}

\looseness=-1 We present numerical results to evaluate the proposed quantum-enabled
 method for characterizing data center flexibility. On a 10-DC system, we first demonstrate the 
spatiotemporal flexibility derived by the proposed method, verify the dispatch feasibility, identify the contributions of different devices,
examine the impact of the flexibility weights, and validate the closed-loop performance on real quantum hardware. We then evaluate
computational scalability against Gurobi across system sizes.

\begin{table}[!t]
\centering
\caption{Parameter Settings}
\label{tab:param}
\vspace{-3pt}
\footnotesize
\renewcommand{\arraystretch}{1.08}
\begin{tabular*}{\linewidth}{@{\extracolsep{\fill}}lr@{}}
\toprule
Parameter & Setting\\
\midrule
Completion deadline $d_j$ (h) & 8\\
Temperature rise per unit of server power $\kappa^B_j$ ($^\circ$C/kW) & 0.9\\
Temperature drop per unit of cooling power $\kappa^C_j$ ($^\circ$C/kW) & 1.5\\
Effect of the ambient temperature $\beta^C_{j,t}$ ($^\circ$C) & 0.5\\
Indoor temperature range $[\underline{\tau}^H_j,\,\overline{\tau}^H_j]$ ($^\circ$C) & $[20.5,\,23.5]$\\
Storage capacity $\overline{E}^S_j$ (kWh) & \makebox[0pt][r]{5\% of daily workload}\\
Charging/discharging power limits $\overline{P}^{ch}_j$, $\overline{P}^{dis}_j$ (kW) & \makebox[0pt][r]{10\% of peak workload}\\
Storage retention factor $\eta_j$ & 0.98\\
\midrule
Number of windows $F$ & 24\\
Number of visible units per qRBM & 192\\
Number of hidden units per qRBM & 256 or 512\\
Number of training allocations $N_{\mathrm{train}}$ & $10^5$\\
Number of candidates $N_{\mathrm{top}}$ & 10\\
Search parameters $N_{\mathrm{cand}}$, $N_{\mathrm{shot}}$, $N_{\mathrm{round}}$, $N_{\mathrm{stall}}$ & 60, 8, 14, 5\\
\bottomrule
\end{tabular*}
%\vspace{-8pt}
\end{table}

\begin{figure*}[!t]
\centering
\includegraphics[width=\textwidth]{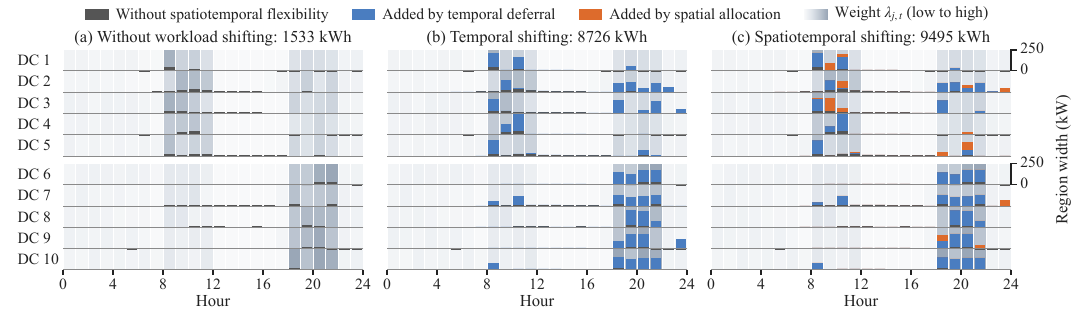}
\caption{Spatiotemporal flexibility of the DCs. (a) Storage and PV
curtailment alone offer little flexibility. (b) Deferring workloads over time
enlarges the region in high-price hours. (c) Allocating workloads across DCs
further enlarges it.}
\label{fig:region_st}
\end{figure*}

\begin{figure*}[!t]
\centering
\includegraphics[width=\textwidth]{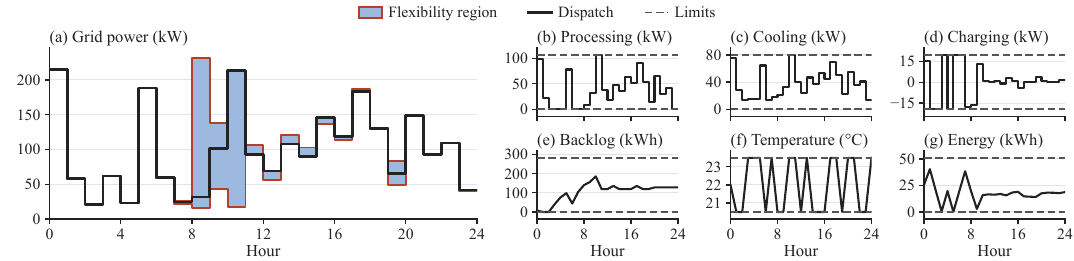}
\caption{Realized dispatch of DC~1 for a trajectory within its flexibility region. (a) Grid power. (b)--(d) Device power. (e)--(g) Device states.}
\label{fig:realized}
\end{figure*}

\begin{figure}[!t]
\centering
\includegraphics[width=\linewidth]{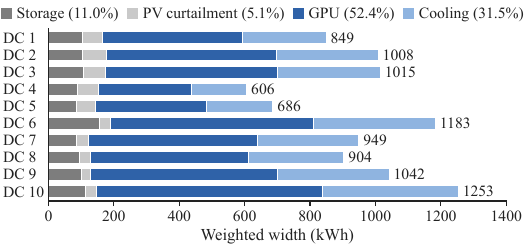}
\caption{Flexibility components of each DC and their contributions.}
\label{fig:region_comp}
\end{figure}

\subsection{Settings}
\label{sec:case_settings}
We test the proposed method over $T=24$ hourly periods using workloads built from the
Alibaba GPU cluster trace~\cite{alibaba2023gputrace}, with the main parameters listed
in Table~\ref{tab:param}.
The jobs are grouped into workload classes by GPU request and submission time, and
every DC hosts ten classes. Each job runs for 2~h at 1~kW per GPU. The weights
$\lambda_{j,t}$ follow normalized time-of-use prices~\cite{yang2013tou} with random hourly variations, and
are lower when on-site PV generation is abundant. To reflect geographic diversity, the DCs are
split into two groups: the weights are highest in the morning (8--12~h) for DCs 1--5 and in the
evening (18--22~h) for DCs 6--10. The DCs also differ in GPU capacity and on-site PV.
The processing power capacity $\overline{P}^B_j$ ranges from 69 to 131~kW, and the maximum
cooling power $\overline{P}^C_j$ is $0.75\overline{P}^B_j$. The idle power
$P^{\mathrm{idle}}_j$ is constant and equals $0.25\overline{P}^B_j$.
As the classical benchmark, we use Gurobi to solve the full
MILP~\eqref{eq:P1} on eight CPU threads.

\subsection{Value of Spatiotemporal Flexibility}
\label{sec:case_flex}

\looseness=-1 Fig.~\ref{fig:region_st} compares the power flexibility values of the 10-DC, 100-class system
in three cases. Without workload shifting, workloads follow a fixed processing schedule, and
only storage and PV curtailment provide flexibility. With temporal shifting, workloads can be
deferred within their deadlines under a fixed allocation, which raises the total weighted width
from 1533 to 8726~kWh. With the proposed spatiotemporal characterization, workloads are
adaptively allocated according to the differences among DCs, which further increases the power flexibility. In the high-weight hours, each group of DCs can
lower its grid power by more than 70\% from the upper trajectory to the lower one.
By capturing both temporal and spatial workload shifting, the proposed characterization enables the DCs to
provide more flexibility to the power grid.

\subsection{Feasibility Verification and Flexibility Contributions}
\label{sec:case_feas}

We further examine the achievability of the power flexibility regions obtained by the proposed method,
the contributions of different devices, and the impact of the weights
$\lambda_{j,t}$ assigned to the flexibility in each period.
To verify the achievability, for each DC, we randomly generate 1000 grid power
trajectories within its region and recover the corresponding operation by the
strategy~\eqref{eq:exec_alpha}--\eqref{eq:exec_setpoint}. The backlog, stored energy, and indoor temperature remain within
their limits and the deadlines are met in all cases, which validates Proposition~\ref{prop:box}. Fig.~\ref{fig:realized} shows the
realized dispatch of DC~1 for one of these trajectories, where the power of each device and the corresponding state stay within their limits.

Fig.~\ref{fig:region_comp} shows how GPU processing, cooling, storage, and PV curtailment contribute
to the weighted width of each DC's power flexibility region. GPU processing and cooling contribute the most at every DC and
together account for more than 80\% of the total weighted width. Storage and PV curtailment
contribute similar amounts across DCs, whereas the contributions of GPU processing and cooling
vary considerably, leading to different widths of the DCs.

\begin{figure}[!t]
\centering
\includegraphics[width=\linewidth]{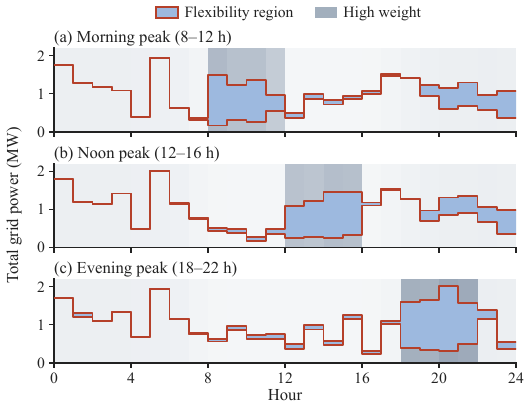}
\caption{Flexibility regions of all DCs for different peak-weight hours.}
\label{fig:weights}
\end{figure}

Fig.~\ref{fig:weights} further shows the impact of the weights $\lambda_{j,t}$ on the
aggregate flexibility region of all DCs. When the weights of all
DCs peak in the morning, at noon, or in the evening, the flexibility is mainly
concentrated in the corresponding hours. The grid
operator can thus adjust the weights to obtain flexibility when it is most needed.

\subsection{Validation on Quantum Hardware}
\label{sec:case_hw}

\begin{table*}[!t]
\centering
\caption{Quantum Resources and Computational Performance for Systems of Different Sizes}
\label{tab:scale}
\footnotesize
\setlength{\tabcolsep}{2.5pt}
\renewcommand{\arraystretch}{1.0}
\newcommand{\pc}[1]{\,{\color[gray]{0.45}(#1)}}
\begin{tabular*}{\textwidth}{@{\extracolsep{\fill}}cccccccccc@{}}
\toprule
\multirow{3}{*}{DCs $J$} & \multirow{3}{*}{Classes $C$} & \multicolumn{2}{c}{Direct MILP (Gurobi)} & \multicolumn{5}{c}{Proposed method} & Speedup\\
\cmidrule(lr){3-4}\cmidrule(lr){5-9}
 & & Variables & Time & Qubits\,/ & \multicolumn{3}{c}{Optimality gap (\%)} & Time (s) & \\
\cmidrule(lr){6-8}
 & & (bin.\,/\,cont.) & (s) & Spins & SA $3\times1000$ & SA $5\times3000$ & ICM & ser.\,/\,par. & ser.\,/\,par.\\
\midrule
5 & 50 & 250\,/\,1200 & 0.9 & 64\,/\,445 & 0.05\pc{0.00--0.36} & 0.00\pc{0.00--0.08} & 0.00\pc{0.00--0.00} & 21.9\,/\,3.02 & 0.04\,/\,0.3\\
10 & 100 & 1000\,/\,2400 & 492.9 & 250\,/\,458 & 3.12\pc{2.29--5.10} & 2.49\pc{1.90--3.51} & 1.84\pc{1.01--2.58} & 53.5\,/\,3.04 & \textbf{9.2}\,/\,\textbf{162}\\
20 & 200 & 4000\,/\,4800 & 30\,387 & 1000\,/\,451 & 6.52\pc{4.74--8.96} & 4.78\pc{3.43--6.02} & 3.12\pc{2.31--3.83} & 191\,/\,3.10 & \textbf{159}\,/\,\textbf{9790}\\
30 & 300 & 9000\,/\,7200 & 168\,594 & 2250\,/\,483 & 10.90\pc{8.70--14.44} & 8.81\pc{7.08--10.68} & 6.20\pc{5.20--7.94} & 420\,/\,3.21 & \textbf{402}\,/\,\textbf{52\,471}\\
40 & 400 & 16\,000\,/\,9600 & $>$360\,000$^{\mathrm{a}}$ & 4000\,/\,478 & 15.05\pc{12.57--18.46} & 11.66\pc{9.87--14.00} & 9.40\pc{8.24--11.02} & 738\,/\,3.38 & {\boldmath$>$}\textbf{487}\,/\,{\boldmath$>$}\textbf{106\,000}\\
\bottomrule
\end{tabular*}

\vspace{2pt}
\parbox{\textwidth}{\footnotesize Spins: maximum per DC. {Gaps (10th--90th percentiles) and times: medians over 30 emulated runs.} Ser.\,/\,par.: serial\,/\,parallel execution. $^{\mathrm{a}}$100-h limit reached.}
\end{table*}

\begin{figure}[!t]
\centering
\includegraphics[width=\linewidth]{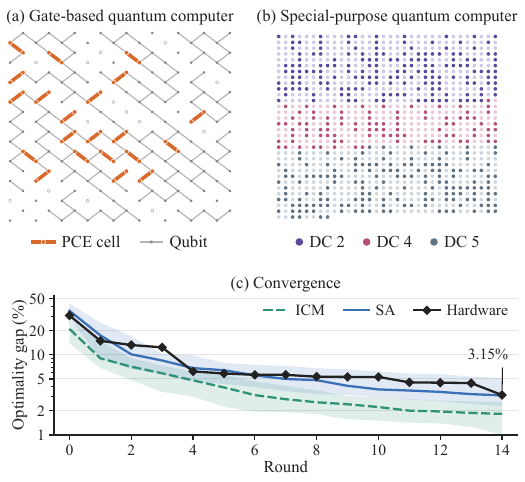}
\caption{Validation on quantum hardware. (a) Qubit pairs that host the PCE cells.
(b) Spins that solve the qRBMs of three DCs in one CIM task ({382, 239, and 379 spins;} dark: $+1$, light: $-1$).
(c) Optimality gap over the rounds on hardware and in emulation (medians with 10th--90th
percentiles).}
\label{fig:hwloop}
\end{figure}

We next validate the proposed method on real quantum hardware
for the 10-DC system. The PCE circuits are run on the 180-qubit
OriginQ Wukong superconducting processor. To reduce hardware errors, the two-qubit cells
of each circuit are prepared on only 21 selected pairs of coupled qubits with low errors, as
shown in Fig.~\ref{fig:hwloop}(a). The Ising problems of the qRBMs are solved on the QBoson-1000
CIM with 1000 spins. Since {each reduced Ising problem has} fewer than 500 spins, several DCs are solved in one task, as shown in
Fig.~\ref{fig:hwloop}(b).

Fig.~\ref{fig:hwloop}(c) shows the optimality gap over the rounds, relative to the optimal
value of~\eqref{eq:P1}. The hardware run converges to a gap of 3.15\%, and the trajectories of all
DCs satisfy~\eqref{eq:cert}. For comparison, the method is also emulated on a classical computer,
using simulated annealing (SA) or iterated conditional modes (ICM)~\cite{besag1986icm} to
emulate the CIM. The hardware run converges similarly to the emulation and reaches
nearly the same gap as SA. The runtime is
evaluated under two execution modes. Under serial execution, all circuits and Ising tasks run one
after another, whereas under parallel execution, those in the same round run simultaneously on
multiple machines. Excluding the cloud queuing
time~\cite{hamerly2019experimental}, the total runtime is {53.3~s under serial and
2.97~s under parallel execution}, corresponding to speedups of 9.2$\times$ and
166$\times$ over Gurobi.

\subsection{Computational Performance and Scalability}
\label{sec:case_perf}

\looseness=-1 To verify the scalability of the proposed method, we further test it on systems with 5 to 40
DCs and compare it with Gurobi. The proposed method is emulated on a classical computer in this
test. For PCE, the quantum states of the circuits are simulated, and the allocations are obtained
by sampling their measurement outcomes. For the qRBMs, we use SA with 3 reads of 1000 sweeps (SA
$3\times1000$), which is the closest to the hardware, SA with 5 reads of 3000 sweeps (SA
$5\times3000$), and ICM to emulate the CIM. The results are summarized in
Table~\ref{tab:scale}, including the size of the MILP, the required qubits and spins, the
optimality gap, and the {median solution time over 30 emulated runs, projected from the hardware runtimes}.

\looseness=-1 As the system grows, the solution time of Gurobi increases rapidly, and the 40-DC problem is
not solved to optimum within the time limit. In contrast, the additional qubits required by
the proposed method can be split into multiple circuits and submitted separately, so its runtime
increases only linearly with the number of binary variables under serial execution and remains
nearly constant under parallel execution. The speedup thus becomes more significant on larger
systems. Although the optimality gap widens with the system size, the proposed method retains most of
the optimal flexibility while greatly reducing the solution time.

\section{Conclusion}
\label{sec:conclusion}

\looseness=-1 In this paper, we characterize the spatiotemporal power flexibility of AI DCs and solve the
resulting problem using quantum computing. The flexibility of each DC is represented by a power
flexibility region, and we prove that every power trajectory within the region is
achievable, so the grid operator can dispatch the DCs without access to their internal details.
The problem is decomposed into a workload allocation problem, solved using PCE on
a gate-based quantum computer, and a set of per-DC flexibility maximization problems, whose binding
constraints are predicted by qRBMs on a special-purpose quantum computer.

Case studies demonstrate the effectiveness of the proposed method with the following findings:
(1) By capturing both temporal and spatial workload shifting, the proposed characterization
enables the DCs to provide several times the power flexibility available without workload shifting.
(2) The speedup over Gurobi increases with the system size. In emulation with 30 and 40~DCs, the
solution time is reduced by more than 99.7\% while most of the optimal flexibility is retained.
Validation on real quantum hardware for the 10-DC system gives results close to those from emulation.

Future work includes extending the characterization to an online setting with uncertain workload
arrivals and PV generation, and applying the quantum-enabled solution method to other power system
problems with a similar structure.

\bibliographystyle{IEEEtran}
\bibliography{refs}

@IEEEtranBSTCTL{IEEEtranBSTCTL:no-dash,
  CTLdash_repeated_names = "no"
}

@article{lucas2014ising,
  author  = {Andrew Lucas},
  title   = {Ising formulations of many {NP} problems},
  journal = {Frontiers in Physics},
  volume  = {2},
  pages   = {5},
  year    = {2014},
  doi     = {10.3389/fphy.2014.00005}
}

@article{sciorilli2025towards,
  title={Towards large-scale quantum optimization solvers with few qubits},
  author={Sciorilli, Marco and Borges, Lucas and Patti, Taylor L and Garc{\'\i}a-Mart{\'\i}n, Diego and Camilo, Giancarlo and Anandkumar, Anima and Aolita, Leandro},
  journal={Nature Communications},
  volume={16},
  number={1},
  pages={476},
  year={2025},
  publisher={Nature Publishing Group UK London}
}

@article{fuller2024qrao,
  author  = {Bryce Fuller and Charles Hadfield and Jennifer R. Glick and
            Takashi Imamichi and Toshinari Itoko and Richard J. Thompson and
            Yang Jiao and Marna M. Kagele and Adriana W. Blom-Schieber and
            Rudy Raymond and Antonio Mezzacapo},
  title   = {Approximate Solutions of Combinatorial Problems via Quantum Relaxations},
  journal = {IEEE Transactions on Quantum Engineering},
  volume  = {5},
  pages   = {1--15},
  year    = {2024},
  doi     = {10.1109/TQE.2024.3421294}
}

@book{nielsen2000quantum,
  title={Quantum Computation and Quantum Information},
  author={Nielsen, Michael A. and Chuang, Isaac L.},
  year={2000},
  publisher={Cambridge University Press},
  address={Cambridge, U.K.}
}

@techreport{iea2025energyai,
  author       = {{International Energy Agency (IEA)}},
  title        = {Energy and {AI}},
  institution  = {International Energy Agency},
  address      = {Paris, France},
  year         = {2025},
  url          = {https://www.iea.org/reports/energy-and-ai},
}

@article{radovanovic2023carbonaware,
  author       = {Radovanovi\'{c}, Ana and Koningstein, Ross and Schneider, Ian and Chen, Bokan and Duarte, Alexandre and Roy, Binz and Xiao, Diyue and Haridasan, Maya and Hung, Patrick and Care, Nick and Talukdar, Saurav and Mullen, Eric and Smith, Kendal and Cottman, MariEllen and Cirne, Walfredo},
  title        = {Carbon-Aware Computing for Datacenters},
  journal      = {IEEE Transactions on Power Systems},
  volume       = {38},
  number       = {2},
  pages        = {1270--1280},
  year         = {2023},
  month        = mar,
  doi          = {10.1109/TPWRS.2022.3173250}
}

@article{zhao2023optimal,
  title={Optimal data center energy management with hybrid quantum-classical multi-cuts {Benders}' decomposition method},
  author={Zhao, Zhongqi and Fan, Lei and Han, Zhu},
  journal={IEEE Transactions on Sustainable Energy},
  volume={15},
  number={2},
  pages={847--858},
  year={2024},
  doi={10.1109/TSTE.2023.3309244},
  publisher={IEEE}
}

@book{pistikopoulos2020mpp,
  author    = {Efstratios N. Pistikopoulos and Nikolaos A. Diangelakis and Richard Oberdieck},
  title     = {Multi-Parametric Optimization and Control},
  publisher = {Wiley},
  year      = {2020},
  doi       = {10.1002/9781119265245}
}

@misc{alibaba2023gputrace,
  author       = {{Alibaba Cluster Trace Program}},
  title        = {{cluster-trace-gpu-v2023}},
  howpublished = {Alibaba Cluster Data Repository,
                  \url{https://github.com/alibaba/clusterdata/tree/master/cluster-trace-gpu-v2023}},
  year         = {2023},
  note         = {Dataset; accessed 16 August 2026}
}

@inproceedings{xie2024online,
  title={Online low-carbon workload, energy, and temperature management of distributed data centers},
  author={Xie, Rui and Chen, Yue and Weng, Xi},
  booktitle={IET Conference Proceedings CP910},
  volume={2024},
  number={33},
  pages={536--542},
  publisher={IET},
  address={Stevenage, U.K.},
  year={2024},
  doi={10.1049/icp.2025.0507}
}

@article{gu2014cost,
  title={Cost minimization for big data processing in geo-distributed data centers},
  author={Gu, Lin and Zeng, Deze and Li, Peng and Guo, Song},
  journal={IEEE Transactions on Emerging Topics in Computing},
  volume={2},
  number={3},
  pages={314--323},
  year={2014}
}

@article{yang2013tou,
  title={A game-theoretic approach for optimal time-of-use electricity pricing},
  author={Yang, Peng and Tang, Gongguo and Nehorai, Arye},
  journal={IEEE Transactions on Power Systems},
  volume={28},
  number={2},
  pages={884--892},
  year={2013},
  doi={10.1109/TPWRS.2012.2207134}
}

@article{besag1986icm,
  title={On the statistical analysis of dirty pictures},
  author={Besag, Julian},
  journal={Journal of the Royal Statistical Society: Series B (Methodological)},
  volume={48},
  number={3},
  pages={259--302},
  year={1986}
}

@article{wu2023incentivizing,
  author = {Wu, Zhaoyuan and Chen, Lin and Wang, Jianxiao and Zhou, Ming and Li, Gengyin and Xia, Qing},
  title = {Incentivizing the Spatiotemporal Flexibility of Data Centers Toward Power System Coordination},
  journal = {IEEE Transactions on Network Science and Engineering},
  volume = {10},
  number = {3},
  pages = {1766--1778},
  year = {2023},
  doi = {10.1109/TNSE.2023.3234445}
}

@article{li2024computation,
  author = {Li, Chuyi and Zheng, Kedi and Guo, Hongye and Kang, Chongqing and Chen, Qixin},
  title = {Computation-Power Coupled Modeling for {IDCs} and Collaborative Optimization in {ADNs}},
  journal = {IEEE Transactions on Smart Grid},
  volume = {15},
  number = {3},
  pages = {2762--2775},
  year = {2024},
  doi = {10.1109/TSG.2023.3321376}
}

@article{wang2026demand,
  author = {Wang, Peng and Liu, Wenyu and Yan, Yuejun and Cao, Yujie and Wang, Zhaoyang and Dehghanian, Payman and Ding, Zhaohao},
  title = {Demand Flexibility Quantification for Data Centers: A Chance Constrained Bi-Level Model},
  journal = {IEEE Transactions on Industry Applications},
  volume = {62},
  number = {3},
  pages = {5079--5090},
  year = {2026},
  doi = {10.1109/TIA.2025.3619471}
}

@article{zhang2024power,
  author = {Zhang, Sheng and Gao, Jinkun and Qian, Hao and Yu, Juan and Luo, Shaojie and Guo, Qiang},
  title = {Power System Operational Reliability Assessment Based on the Data Center Energy Consumption Elastic Space},
  journal = {Frontiers in Energy Research},
  volume = {12},
  pages = {1370861},
  year = {2024},
  doi = {10.3389/fenrg.2024.1370861}
}

@article{chen2025energy,
  author = {Chen, Shuting and Xu, Sen and Li, Yajie and Liang, Gang and Ma, Mengnan and Jiang, Junhan and Lin, Wei},
  title = {Energy Consumption Modeling and Elastic Space Computation of Data Centers Considering Spatiotemporal Transfer Flexibility},
  journal = {Energies},
  volume = {18},
  number = {24},
  pages = {6449},
  year = {2025},
  doi = {10.3390/en18246449}
}

@article{han2026dispatchable,
  author = {Han, Jianpei and Du, Ershun and Du, Bojun and Li, Yaowang and Guo, Jingrong and Zhang, Ning and Kang, Chongqing},
  title = {Evaluating the Dispatchable Capacity of Cross-Regional Data Center Clusters Toward Power System Operation},
  journal = {IEEE Transactions on Smart Grid},
  volume = {17},
  number = {2},
  pages = {1180--1193},
  year = {2026},
  doi = {10.1109/tsg.2025.3623107}
}

@inproceedings{fan2026harnessing,
  author = {Fan, Yingrui and Zhao, Junbo},
  title = {Harnessing Flexible Spatial and Temporal Data Center Workloads for Grid Regulation Services},
  booktitle = {2026 IEEE Power \& Energy Society General Meeting (PESGM)},
  pages = {1--5},
  year = {2026},
  doi = {10.1109/pesgm58988.2026.11693318}
}

@misc{nguyen2026scaling,
  author    = {Nguyen, Kien X. and Safro, Ilya and Liu, Xiaoyuan},
  title     = {Scaling Quantum Optimization for Unit Commitment via {Pauli} Correlation Encoding},
  year      = {2026},
  doi       = {10.48550/arXiv.2605.17145},
  eprint    = {2605.17145},
  archiveprefix = {arXiv},
  note      = {arXiv:2605.17145}
}

@article{morstyn2024opportunities,
  author    = {Morstyn, Thomas and Wang, Xiangyue},
  title     = {Opportunities for quantum computing within net-zero power system optimization},
  journal   = {Joule},
  volume    = {8},
  number    = {6},
  pages     = {1619--1640},
  year      = {2024},
  month     = jun,
  publisher = {Elsevier BV},
  doi       = {10.1016/j.joule.2024.03.020}
}

@article{nikmehr2022quantum,
  author    = {Nikmehr, Nima and Zhang, Peng and Bragin, Mikhail A.},
  title     = {Quantum Distributed Unit Commitment: An Application in Microgrids},
  journal   = {IEEE Transactions on Power Systems},
  volume    = {37},
  number    = {5},
  pages     = {3592--3603},
  year      = {2022},
  month     = sep,
  publisher = {Institute of Electrical and Electronics Engineers (IEEE)},
  doi       = {10.1109/TPWRS.2022.3141794}
}

@article{hamerly2019experimental,
  author    = {Hamerly, Ryan and Inagaki, Takahiro and McMahon, Peter L. and Venturelli, Davide and Marandi, Alireza and Onodera, Tatsuhiro and Ng, Edwin and Langrock, Carsten and Inaba, Kensuke and Honjo, Toshimori and Enbutsu, Koji and Umeki, Takeshi and Kasahara, Ryoichi and Utsunomiya, Shoko and Kako, Satoshi and Kawarabayashi, Ken-ichi and Byer, Robert L. and Fejer, Martin M. and Mabuchi, Hideo and Englund, Dirk and Rieffel, Eleanor and Takesue, Hiroki and Yamamoto, Yoshihisa},
  title     = {Experimental investigation of performance differences between coherent {Ising} machines and a quantum annealer},
  journal   = {Science Advances},
  volume    = {5},
  number    = {5},
  pages     = {eaau0823},
  year      = {2019},
  month     = may,
  doi       = {10.1126/sciadv.aau0823}
}

@article{tsiligkaridis2025distributed,
  author = {Tsiligkaridis, Athanasios and Andrianesis, Panagiotis and Coskun, Ayse K. and Caramanis, Michael C. and Paschalidis, Ioannis Ch.},
  title = {Distributed Economic Dispatch in Power Networks Incorporating Data Center Flexibility},
  journal = {IEEE Transactions on Sustainable Computing},
  volume = {10},
  number = {4},
  pages = {768--783},
  year = {2025},
  doi = {10.1109/tsusc.2025.3538817}
}

@article{ajagekar2019quantum,
  author = {Ajagekar, Akshay and You, Fengqi},
  title = {Quantum computing for energy systems optimization: Challenges and opportunities},
  journal = {Energy},
  volume = {179},
  pages = {76--89},
  year = {2019},
  doi = {10.1016/j.energy.2019.04.186}
}

@article{wang2013coherent,
  author    = {Wang, Zhe and Marandi, Alireza and Wen, Kai and Byer, Robert L. and Yamamoto, Yoshihisa},
  title     = {Coherent {Ising} machine based on degenerate optical parametric oscillators},
  journal   = {Physical Review A},
  volume    = {88},
  number    = {6},
  pages     = {063853},
  year      = {2013},
  doi       = {10.1103/PhysRevA.88.063853}
}

@article{chen2022robust,
  title={Robust generation dispatch with strategic renewable power curtailment and decision-dependent uncertainty},
  author={Chen, Yue and Wei, Wei},
  journal={IEEE Transactions on Power Systems},
  volume={38},
  number={5},
  pages={4640--4654},
  year={2022},
  publisher={IEEE}
}

\vspace{-\lastskip}\pagebreak

\appendices
\section{Proof of Proposition~\ref{prop:box}}
\label{app:box}

\begin{proof}
Fix $j$ and a grid power trajectory $p^G_j\in\Fbox_j$. For each $t$, choose
$\alpha_{j,t}\in[0,1]$ such that
$p^G_{j,t}=\alpha_{j,t}\check p^G_{j,t}+(1-\alpha_{j,t})\hat p^G_{j,t}$,
which exists by~\eqref{eq:order_grid}. Construct $y^*_j$ as the period-by-period convex combination of the two
trajectories with these weights, i.e.,
$p^{*}_{j,t}=\alpha_{j,t}\check p_{j,t}+(1-\alpha_{j,t})\hat p_{j,t}$ for
each of $p^B$, $p^e$, $p^C$, $p^{PV}$, and $p^G$. The grid power of
$y^*_j$ equals $p^G_j$ by construction. We show that
$y^*_j\in\Yset_j(D_j(x))$, which implies $p^G_j\in\mathcal{P}_j(x)$. Note
that $\hat y_j$, $\check y_j$, and $y^*_j$ share the same workload profile
$D_j(x)$ and the same initial values $q^B_{j,0}$, $e^S_{j,0}$, and
$\tau^H_{j,0}$.

% Construct $y^*_j$ by mixing the two
% trajectories period by period with the same weight, i.e.,
% $p^{*}_{j,t}=\alpha_{j,t}\check p_{j,t}+(1-\alpha_{j,t})\hat p_{j,t}$ for each
% of $p^B$, $p^e$, $p^C$, $p^{PV}$, and $p^G$. Its grid power equals $p^G_j$ by
% construction. We show $y^*_j\in\Yset_j(D_j(x))$, so that
% $p^G_j\in\mathcal{P}_j(x)$.

\emph{Per-period constraints.} The limits~\eqref{eq:queue_rate},
\eqref{eq:storage_power}, \eqref{eq:thermal_power}, \eqref{eq:balance_limits}
and the balance~\eqref{eq:balance_eq} each involve the variables of a single
period. Both trajectories satisfy them, and the set of period-$t$ variables
satisfying them is convex, so the mixture with weight $\alpha_{j,t}$
satisfies them as well.

\emph{Cumulative constraints.} Since $\alpha_{j,t}$ varies with $t$, the
cumulative states of $y^*_j$ are in general not mixtures of those of the
two trajectories. The orderings~\eqref{eq:order_batch}--\eqref{eq:order_heat}
instead bound them by the states of the two trajectories, as follows.

\emph{Backlog.} By~\eqref{eq:order_batch},
$\check p^B_{j,k}\le p^{B*}_{j,k}\le \hat p^B_{j,k}$ for all $k$. Hence the
cumulative processed workload $\sum_{k=0}^{t}p^{B*}_{j,k}$ of $y^*_j$ lies
between those of the two trajectories for every $t$. By~\eqref{eq:queue_dyn},
the backlog is
$q^B_{j,t+1}=q^B_{j,0}+\sum_{k=0}^{t}(D_{j,k}-p^B_{j,k})$, so it lies between
those of the two trajectories as well,
i.e., $\hat q^B_{j,t+1}\le q^{B*}_{j,t+1}\le \check q^B_{j,t+1}$, where
$\hat q^B$ and $\check q^B$ are the backlogs of the two trajectories.
Constraints~\eqref{eq:queue_backlog} and~\eqref{eq:queue_deadline} bound the
backlog by quantities that {do not depend on the operation}. Both trajectories satisfy them, so $y^*_j$,
which lies between them, satisfies them as well.

\emph{Stored energy.} By~\eqref{eq:order_storage},
$\hat p^e_{j,k}\le p^{e*}_{j,k}\le \check p^e_{j,k}$.
By~\eqref{eq:storage_dyn}, the stored energy is
$e^S_{j,t+1}=\eta_j^{t+1}e^S_{j,0}-\sum_{k=0}^{t}\eta_j^{t-k}p^e_{j,k}$,
which decreases in each $p^e_{j,k}$ since $\eta_j^{t-k}>0$. Hence the
stored energy of $y^*_j$ lies between those of the two trajectories in every
period, so
\eqref{eq:storage_energy} holds.

\emph{Indoor temperature.} Let
$\chi_{j,k}=\kappa^B_j p^B_{j,k}-\kappa^C_j p^C_{j,k}$ denote the controllable
part of the net heat; the idle heat $\kappa^B_jP^{\mathrm{idle}}_j$ and the
ambient term $\beta^C_{j,k}$ are the same for both trajectories. It is
linear in the variables, so
$\chi^*_{j,k}=\alpha_{j,k}\check \chi_{j,k}+(1-\alpha_{j,k})\hat \chi_{j,k}$, and
\eqref{eq:order_heat} gives $\check \chi_{j,k}\le \chi^*_{j,k}\le \hat \chi_{j,k}$.
By~\eqref{eq:thermal_dyn}, the temperature is
$\tau^H_{j,t+1}=\tau^H_{j,0}+\sum_{k=0}^{t}(\chi_{j,k}
+\kappa^B_jP^{\mathrm{idle}}_j-\beta^C_{j,k})$, so the temperature of $y^*_j$
lies between those of the two trajectories in every period, and
\eqref{eq:thermal_temp} holds.

Therefore $y^*_j\in\Yset_j(D_j(x))$, and $\Fbox_j\subseteq\mathcal{P}_j(x)$.
\end{proof}

\end{document}